\documentclass[11pt]{article}

\usepackage{amsmath,amssymb,amsthm}
\usepackage[margin=1.2in]{geometry}

\theoremstyle{plain}
\newtheorem{theorem}{Theorem}[section]
\newtheorem{proposition}[theorem]{Proposition}
\newtheorem{definition}[theorem]{Definition}

\theoremstyle{remark}
\newtheorem*{remark}{Remark}

\newcommand{\Prob}{\mathrm{Prob}}
\newcommand{\Coup}{\mathsf{Coup}}
\newcommand{\id}{\mathrm{id}}

\title{The Coupling Operad: a Globally Defined Operad of Cube Probabilities}
\author{Xuexing Lu\\
School of Mathematics and Statistics, Zaozhuang University\\
\texttt{xxlu@uzz.edu.cn}}
\date{}

\begin{document}

\maketitle

\begin{abstract}
On the family $\mathcal{P}_n = \Prob([0,1]^n)$, Lu constructed a symmetric cooperad of disintegration and a non-unital partial operad of combination. We observe that the same family carries a third, globally defined symmetric topological operad: the \emph{coupling operad} $\Coup_\square$, where composition is given by multiplicative coordinate scaling $\Phi_i(u;v) = (u_1,\dots,u_i v_1,\dots,u_i v_m,\dots,u_n)$. We prove the operad axioms and note that its simplex-restricted sub-operad $\Coup_\Delta$ is the probabilistic lift of the classical simplex operad.
\end{abstract}

\section{Introduction}

Xuexing Lu~\cite{Lu2026} recently showed that the spaces $\mathcal{P}_n = \Prob([0,1]^n)$ support two complementary algebraic structures: a symmetric cooperad of disintegration and a non-unital partial symmetric operad of combination, together forming DisCo algebra.

In this short note we point out a third structure on the same family, of a more elementary nature: a globally defined symmetric topological operad given by scaling substitution. No CDF summaries, no conditional kernels---merely the observation that if $(U_1,\dots,U_a)\sim\alpha$ and $(V_1,\dots,V_b)\sim\beta$, then inserting $V$ into the $i$-th slot of $U$ via
\[
U_i \cdot (V_1,\dots,V_b) = (U_iV_1,\dots,U_iV_b)
\]
defines an associative composition law. We call the resulting operad the \emph{coupling operad} $\Coup_\square$.

The construction is straightforward; the point is that it was previously unnoticed, and it coexists with (but is independent of) the DisCo structures on the same objects. This note sits within the broader categorical probability literature, from the Giry monad~\cite{Giry1982} to operadic characterizations of entropy~\cite{BFL2011}. We briefly clarify the relation to the Giry monad in Section~\ref{sec:giry}.

\section{Definition}
\label{sec:def}

Let $\Prob(X)$ denote Borel probability measures on a compact Polish space $X$, equipped with the weak topology.

\begin{definition}
\label{def:operad}
The coupling operad $\Coup_\square$ has arity set $\mathbb{N} = \{1,2,3,\dots\}$ (no nullary operations). For each arity $n \ge 1$,
\[
\Coup_\square(n) := \Prob([0,1]^n).
\]

For $\alpha\in\Coup_\square(a)$, $\beta\in\Coup_\square(b)$, and $1\le i\le a$, define
\[
\Phi_i : [0,1]^a \times [0,1]^b \longrightarrow [0,1]^{a+b-1}
\]
by
\[
\Phi_i(u;v) = (u_1,\dots,u_{i-1},\,u_i v_1,\dots,u_i v_b,\,u_{i+1},\dots,u_a).
\]

Partial composition is the pushforward:
\[
\alpha \circ_i \beta := (\Phi_i)_*(\alpha \times \beta).
\]

The symmetric group $\Sigma_n$ acts by coordinate permutation. The unit is $\mathbf{1} := \delta_1 \in \Coup_\square(1)$.
\end{definition}

\begin{remark}
We do not include $n=0$ because $\Prob([0,1]^0) = \Prob(\mathrm{pt})$ is a singleton, contributing no nontrivial nullary operation. The operad is therefore non-nullary (positive arity only), consistent with the classical simplex operad.
\end{remark}

\section{Main result}

\begin{theorem}
\label{thm:operad}
$(\Coup_\square, \circ_i, \delta_1)$ is a symmetric topological operad (with arities in $\mathbb{N}$).
\end{theorem}

\begin{proof}
Associativity reduces to the pointwise identity
\[
(U_i V_j) W_k = U_i (V_j W_k)
\]
for $U_i,V_j,W_k \in [0,1]$. This implies the following equality of maps
\[
\Phi_{i+j-1} \circ (\Phi_i \times \id_{\,[0,1]^c})
=
\Phi_i \circ (\id_{\,[0,1]^a} \times \Phi_j)
\]
as maps $[0,1]^a \times [0,1]^b \times [0,1]^c \to [0,1]^{a+b+c-2}$. To verify this, let $(u;v;w) \in [0,1]^a \times [0,1]^b \times [0,1]^c$. On the left-hand side, the $(i+j-1)$-th block of size $c$ is $(u_i v_j) w_\ell$ for $\ell=1,\dots,c$. On the right-hand side, the $i$-th block of size $b+c-1$ has its $j$-th sub-block of size $c$ given by $u_i (v_j w_\ell)$ for $\ell=1,\dots,c$. Since multiplication in $[0,1]$ is associative, these coordinates coincide; all other coordinates (those outside the inserted blocks) are copied identically from $u$. Hence the maps are equal.

Pushforward commutes with map composition, so for any $\alpha\in\Coup_\square(a)$, $\beta\in\Coup_\square(b)$, $\gamma\in\Coup_\square(c)$:
\[
(\alpha \circ_i \beta) \circ_{i+j-1} \gamma = \alpha \circ_i (\beta \circ_j \gamma).
\]

The unit axiom holds because $1 \cdot v = v$ implies $\delta_1 \circ_1 \beta = \beta$ and $\alpha \circ_i \delta_1 = \alpha$. Symmetric group equivariance is immediate from coordinate permutation commuting with scaling. Continuity of $\circ_i$ follows from continuity of $\Phi_i$ and continuity of pushforward under weak convergence of Borel probability measures on compact Polish spaces.
\end{proof}

\section{Simplex sub-operad}
\label{sec:simplex}

The classical simplex operad $\mathbf{P}$ (studied by Leinster, Baez--Fritz--Leinster, etc.) is defined as follows: for each $n\ge 1$, $\mathbf{P}(n) = \Delta^{n-1}$ where
\[
\Delta^{n-1} = \Bigl\{p = (p_1,\dots,p_n) \in [0,1]^n : \sum_{k=1}^n p_k = 1\Bigr\}.
\]
Partial composition of deterministic weights is
\[
p \circ_i q = (p_1,\dots,p_{i-1},\,p_i q_1,\dots,p_i q_m,\,p_{i+1},\dots,p_n) \in \Delta^{a+b-2}
\]
for $p\in\mathbf{P}(a)$, $q\in\mathbf{P}(b)$. The unit is $(1)\in\Delta^0$.

Now let
\[
\Coup_\Delta(n) := \Prob(\Delta^{n-1}) \subset \Coup_\square(n).
\]

\begin{proposition}
$\Coup_\Delta$ is a symmetric sub-operad of $\Coup_\square$. Moreover, expectation $\mathbb{E} : \Coup_\Delta(n) \to \Delta^{n-1}$ is an operad homomorphism onto $\mathbf{P}$.
\end{proposition}

\begin{proof}
For $p\in\Delta^{a-1}, q\in\Delta^{b-1}$, $\sum_{k\ne i}p_k + p_i\sum_j q_j = (1-p_i)+p_i = 1$, so $\Phi_i$ preserves the simplex. The homomorphism property follows from linearity of expectation:
\[
\mathbb{E}[\alpha \circ_i \beta] = \mathbb{E}[\alpha] \circ_i \mathbb{E}[\beta].
\]
\end{proof}

Thus $\Coup_\Delta$ is the natural probabilistic lift of the discrete simplex operad~\cite{BFL2011}.

\section{Relation to DisCo and Giry monad}
\label{sec:giry}

Lu~\cite{Lu2026} defines on $\mathcal{P}_\bullet$ a cooperad of disintegration (compressing blocks to joint CDFs) and a non-unital partial operad of combination (reconstructing via conditional kernels). The coupling operad is a \emph{different} structure on the same objects:

\begin{itemize}
\item DisCo composition: conditional-kernel reconstruction on block partitions.
\item Coupling composition: multiplicative scaling of one measure by another.
\end{itemize}

They are not mutually reducible. The coupling operad is globally defined and unital; DisCo combination is partial and non-unital. Both coexist on $\Prob([0,1]^\bullet)$.

\subsection{Giry monad on $\mathcal{P}_n$}

The Giry monad $\mathcal{G}$ is an endofunctor on the category of measurable spaces:
\[
\mathcal{G}(X) = \Prob(X),
\]
with unit $\eta_X(x) = \delta_x$ and multiplication (join)
\[
\mu_X(\Pi) = \int \nu \,d\Pi(\nu) \quad \text{for } \Pi \in \Prob(\Prob(X)).
\]
For $X = [0,1]^n$, we recover exactly $\mathcal{P}_n = \Prob([0,1]^n) = \mathcal{G}([0,1]^n)$. Thus \emph{at the level of objects}, the coupling operad and the Giry monad coincide: they assign the same space to each arity $n$.

The algebraic operations, however, are entirely different. The Giry monad provides \emph{Kleisli composition} of Markov kernels:
\[
(l \circ k)(x) = \int_Y l(y)\,dk(x),
\]
a global operation (no arity constraints, no slot indexing) that integrates over intermediate spaces. By contrast, an operad has explicit partial compositions $\circ_i$ with fixed arity constraints, symmetric group actions, and a designated unit in each arity. There is no notion of ``the $i$-th slot'' in Kleisli composition, and no notion of ``arity'' in a monad.

\subsection{What ``coexists on the same objects'' means}

To say that the family $\mathcal{P}_n$ ``carries three independent algebraic structures'' means:

\begin{enumerate}
\item \textbf{As a Giry monad}: each $\mathcal{P}_n$ is the value of the Giry construction at $[0,1]^n$. Composition is Kleisli composition of Markov kernels. This is a \emph{global} structure---it works for \emph{any} measurable space $X$, not only $[0,1]^n$.
\item \textbf{As DisCo}: the same spaces $\mathcal{P}_n$ support a cooperad (disintegration via CDF compression) and a partial operad (combination via conditional quantiles). Composition is block-partition reconstruction. This is a \emph{partial} structure with no unit.
\item \textbf{As coupling operad}: the same spaces $\mathcal{P}_n$ support a globally defined symmetric operad with unit. Composition is multiplicative coordinate scaling $\Phi_i$. This is a \emph{strictly positive} (no $0$-ary) structure with explicit slot indexing.
\end{enumerate}

None of these structures implies the others. From the Giry monad axioms one cannot derive the scaling rule $\Phi_i$; from $\Phi_i$ one cannot recover Kleisli composition or conditional-kernel reconstruction. They are \emph{independent facets} of the same underlying probability spaces---different categorical lenses on the same mathematical object.

This independence is not a defect; it is the point. The same family $\Prob([0,1]^\bullet)$ is rich enough to admit multiple incompatible algebraic organizations simultaneously. Recognizing them all clarifies what each one \emph{does} (and does not) capture about probability.

\section{Conclusion}

The family $\mathcal{P}_n = \Prob([0,1]^n)$ admits at least three independent algebraic structures: Giry monad~\cite{Giry1982} (global), DisCo (cooperad + partial operad), and the coupling operad (globally defined symmetric operad). The coupling operad is the simplest of the three---its composition is just random scaling---yet it was not previously identified. We record it here.

\end{document}